\documentclass[11pt]{article}
 
\usepackage[margin=1.1in]{geometry}
\usepackage{amsmath,amssymb,amsthm}
\usepackage{mathtools}
\usepackage{booktabs}
\usepackage{enumitem}
\usepackage{hyperref}
\hypersetup{colorlinks=true, linkcolor=blue, citecolor=blue, urlcolor=blue}
\usepackage{cleveref}
\usepackage{graphicx}
\usepackage{microtype}
\usepackage[numbers,sort&compress]{natbib}
\usepackage{algorithm}
\usepackage{algpseudocode}
\usepackage{nicefrac}
\usepackage{tikz}
\usetikzlibrary{arrows.meta, calc, decorations.pathreplacing,
                patterns, positioning, shapes.geometric, hobby}
\microtypesetup{expansion=false} 
\theoremstyle{plain}
\newtheorem{theorem}{Theorem}[section]
\newtheorem{proposition}[theorem]{Proposition}
\newtheorem{lemma}[theorem]{Lemma}
\newtheorem{corollary}[theorem]{Corollary}
 
\theoremstyle{definition}
\newtheorem{definition}[theorem]{Definition}
\newtheorem{example}[theorem]{Example}
\newtheorem{remark}[theorem]{Remark}
\newtheorem{assumption}[theorem]{Assumption}
 
\newcommand{\R}{\mathbb{R}}
\newcommand{\N}{\mathbb{N}}
\newcommand{\Ec}{\mathcal{E}}
\newcommand{\V}{\mathcal{V}}
\newcommand{\G}{\mathcal{G}}
\newcommand{\one}{\mathbf{1}}

\newcommand{\inner}[2]{\langle #1,\, #2 \rangle}

\newcommand{\vol}{\operatorname{vol}}
\newcommand{\BP}{\mathcal{B}(F)}         
\newcommand{\Xspace}{\mathcal{X}}
\newcommand{\Yspace}{\mathcal{Y}}
\DeclareMathOperator*{\argmin}{argmin}
\DeclareMathOperator*{\argmax}{argmax}

\begin{document}
 
\title{%
  A Dual-Norm Power Method for Nonlinear Eigenproblems\\
  and an Application to Submodular Set Functions
}
\author{Jonathan Laubmann, Manuel Friedrich, Daniel Tenbrinck}
\date{\today}
\maketitle
 
\begin{abstract}
We propose a power method for the computation of nonlinear eigenfunctions of (semi-) norms, which uses the subdifferential of the dual norm.
We prove the strong convergence of a subsequence of this method to a nonlinear eigenfunction in a general Banach space setting which includes popular functionals from various application fields like the total variation.

Our proposed method is applied to the minimization problem of ratios of submodular set functions.
This class of problems includes balanced graph cut problems.
The continuous Lovász extension of the class of submodular set functions, on which we focus in this work, yield (semi-)norms on \(\R^N\).
We show that the subdifferential of their respective dual norms can be computed by solving a linear program.
We compare our presented method with the state-of-the-art inverse power method by Hein and Bühler.
In our numerical experiments we observe a speed-up of our method compared to the inverse power method by a factor of up to 3.9 with otherwise on-par results.
\end{abstract}
 
\tableofcontents
\bigskip

\section{Introduction}
\label{sec:intro}
Nonlinear eigenproblems have a variety of applications in different fields, ranging from image processing and data science to problems in mathematics.
For instance, in image processing nonlinear eigenfunctions describe stable and unstable nodes of denoisers, for example invariants of regularization functionals \cite{HAITFRAENKEL2021103041}.
In data science unsupervised learning can be done with nonlinear spectral clustering on graphs \cite{Hein_Buehler}, while in mathematics optimal embeddings and Poincaré constants can be interpreted from the perspective of a nonlinear eigenvalue problem \cite{HYND2017approxrq}.

All of the mentioned nonlinear eigenproblems are eigenproblems of (semi-)norms, even though the underlying spaces are very different, namely, a general Banach space, a finite dimensional Euclidean space, or even a discrete graph.
In order to develop a framework for the computation of solutions in these different applications, it is helpful to look at the underlying problem from the abstract perspective of eigenproblems of norms on a Banach space.

It was shown in recent works that the nonlinear eigenproblem for norms has an equivalent dual eigenproblem with respect to the dual norms \cite{Bungert_Korolev_infty, tudisco2022nonlinearspectralduality}.
As far as we know, this norm-duality has not yet been employed to develop algorithms for the computation of nonlinear eigenfunctions.

In this work, we will use norm-duality to develop a power method to compute nonlinear eigenfunctions.
Our general framework includes the mentioned variety of applications, from abstract theoretical questions to applied numerical computations.
We validate the effectiveness of the proposed method on an infinite dimensional problem by numerically approximating an eigenfunction of the well-known total variation functional.
We further show that the presented method can be applied to the so-called \textit{ratio problem} of positive, symmetric, normalized, and submodular set functions, which can be seen as discrete convex functions \cite{Lovasz1983}.
The submodularity of the function results in a diminishing return when including an element to a larger set instead of a smaller subset \cite{Bach2013}.
It was shown that minimizing the ratio of submodular set functions yields a nonlinear eigenproblem \cite{Hein_Setzer_2011}.
We test the dual-norm power method in the discrete graph cut setting by comparing it to a state-of-the-art approach proposed by Hein and Bühler \cite{Hein_Buehler}.
\subsection{Related work and contributions}
\paragraph{Related work.}
A dual-norm eigenproblem in finite dimensions was investigated by Tudisco and Zhang \cite{tudisco2022nonlinearspectralduality} and in general Banach spaces by Bungert and Korolev \cite{Bungert_Korolev_infty}.
An eigenproblem based on norm-duality was also used by Schmidt, Benning, and Schönlieb in \cite[Theorem 4.7]{Schmidt2018} as a condition that the inverse scale space flow yields an eigenvector as a solution.
There is a plethora of algorithms for the computation of nonlinear eigenfunctions, which we divide into two approaches, i.e., \textit{flow-based approaches} \cite{Aujol2018_onehomogflow, Bungert2022GFburger, bungert2019computing, COHEN2018Gilboa_flow, Feld_2019, Gilboa2021iterativemeth, NossekG16flowgenerating} and variants of \textit{inverse power methods} \cite{bobkov2025inverseiterationmethodhigher, Farid_B_plpl, Farid_B_2ndplpl, Hein_Buehler, shao2024simpleinversepowermethod, jost2023discretetocontinuousextensionslovaszextension, Hein_Setzer_2011}.
In the special case of nonlinear eigenproblems of submodular set functions, Hein and Setzer extended the previously proposed inverse power method of Hein and Bühler \cite{Hein_Buehler} to submodular functions and differences of convex functions in \cite{Hein_Setzer_2011}.
The inner problem of the inverse power method includes an inversion which is solved by minimizing a convex optimization problem with a primal-dual hybrid gradient (PDHG) approach.
In \cite{jost2023discretetocontinuousextensionslovaszextension}, Jost and Zhang used an inverse power method with a Dinkelbach scheme and a multiway Lovász extension.
To the best of our knowledge, using a dual eigenproblem for the computation of nonlinear eigenfunctions has only been performed in our previous work in \cite{laubmann2025dualityperspectivenonlineareigenproblems} in which we framed the inverse power method as a \textit{Fenchel-dual power method}.
The Fenchel-dual eigenproblem for \(p>1\) becomes the norm-dual eigenproblem in the sense of $\Gamma$-convergence for \(p\to 1\) \cite[Proposition~5]{tudisco2022nonlinearspectralduality}.
When performing this limit transition we move from Fenchel-duality to norm-duality and consequently lose the interpretation that the dual eigenproblem is the eigenproblem of the inverse operator.
Thus, the natural extension of the inverse power method to the case \(p=1\), from the perspective of duality, becomes a \textit{dual-norm power method} instead of an inverse power method.

\paragraph{Contributions and content of this work.}
In \Cref{sec:norm_duality_perspective} we propose and analyze the dual-norm power method, which differs from the inverse power method for absolutely \(1\)-homogeneous functionals.
We show that the dual-norm power method increases the dual Rayleigh quotient monotonically and converges towards a nonlinear eigenfunction.
We validate the proposed method numerically by computing an eigenfunction of the total variation.

We apply this general dual-norm power method in \Cref{sec:submodular_setfunctions} to the discrete problem of minimizing ratios of positive, symmetric, normalized, and submodular set functions.
The continuous relaxation of these set functions, in terms of the Lovász extension, is a semi-norm on \(\R^N\).
In the case of submodular set functions, the inner problem of the dual-norm power method, i.e., calculating a subdifferential of the dual norm, can be transferred back to a discrete setting and solved exactly via a linear program.

We instantiate the application of the dual-norm power method to set functions in \Cref{sec:numerical_experiments} by using it on Cheeger cut problems and comparing it to the state-of-the-art inverse power method from Hein and Bühler in our numerical experiments.
\subsection{Definitions, assumptions, and mathematical prerequisites}\label{subsect:math_prereq}
\paragraph{Nonlinear eigenproblems for norms in Banach spaces.}
Let \(J\) be a norm 
on the Banach space \((X, \|\cdot\|_X)\).
Let \(\lambda_{*}>0\) be such that the following growth condition holds:
\begin{equation}\label{eq:growth}
    \|u\|_X \ \leq \ \frac{1}{\lambda_*} J(u)\quad\forall\, u\in X\,.
\end{equation}
The Rayleigh quotient (RQ) plays an important role in the analysis of nonlinear eigenproblems \cite{laubmann2025dualityperspectivenonlineareigenproblems, Feld_2019, HYND2017approxrq, Bungert2022GFburger, Bungert_Korolev_infty}.
\begin{definition}[Rayleigh quotient]\label{def:RQ}
    We call the map \(R:X\setminus\{0\}\to\R\cup\{+\infty\}\) defined by
    \begin{equation}\label{eq:RQ}\tag{RQ}
        R(u) \ \coloneqq \ \frac{J(u)}{\|u\|_X}\,
    \end{equation}
    the Rayleigh quotient with respect to the functional \(J\).
\end{definition}
The growth condition \eqref{eq:growth} bounds the RQ from below by the nonzero constant \(\lambda_* > 0\).

\begin{definition}[Eigenproblem]\label{def:eigenproblem}
We call \(u\in X\setminus\{0\}\) an eigenvector of \(J\) with eigenvalue \( \lambda \coloneqq R(u)\in\R\) if it fulfills the inclusion
\begin{equation}\label{eq:eigenproblem}
\partial J(u) \cap \lambda\, \partial \|u\|_X \neq \emptyset\,.
\end{equation}
\end{definition}
A particular important eigenvector is the ground-state.
\begin{definition}[Ground-state]\label{def:ground_state}
    A minimizer $u_{GS}$ of the RQ, if it exists, is called ground-state. In other words,
    \[u_{GS} \ \coloneqq \ \argmin_{u\in X\setminus\{0\}}\frac{J(u)}{\|u\|_X}\,.\]
\end{definition}
A ground-state is an eigenvector with smallest eigenvalue \(\lambda_{GS} \coloneqq \min_{u\in X\setminus \{0\}}\frac{J(u)}{\|u\|_X}\), see \cite{Bungert2022GFburger}.

\begin{example}[Linear eigenproblem]
    The linear eigenproblem of symmetric, positive definite matrices can be recovered from \eqref{eq:eigenproblem} by choosing \(J(u) = \sqrt{\langle Au, u\rangle}\) and \(X=\R^N\) with the Euclidean norm.
\end{example}
\paragraph{Mathematical assumptions.}
Within this work we pose the following assumptions:

\begin{assumption}\label{assu:JH}
\((X, \|\cdot\|_X)\) is a reflexive Banach space with dual space \((X^*, \|\cdot\|_{X^*})\).
The functional \(J\) is proper, lower-semi\-conti\-nuous, convex, and absolutely \(1\)-homogeneous on \(X\).
Without further notice, we replace \(X\) with the quotient space \(X/ \mathcal{N}(J)\), where \(\mathcal{N}(J)\) denotes the null-space of \(J\).
\end{assumption}
\begin{assumption}\label{assu:coerc}
There exist  \(\lambda_*>0\) and \(u_*\in X\setminus\{0\}\) such that equality holds for the growth condition in \eqref{eq:growth}.
This means that \(\lambda_*\) is the smallest eigenvalue and \(u_*\) is the respective ground-state \(u_{GS}\).
\end{assumption}
The second assumption holds if the sublevel sets of \(J\) are compact, see \cite[Theorem 1]{Benninger_Burger_GS_SV}.
In particular, it holds in finite dimensions.
\paragraph{Notation and prerequisites.}
We are following the notion of standard textbooks on convex analysis such as \cite{Ekeland99convana, Rockafellar1970convana}.
By $\Gamma_0(X)$ we denote the class of proper, lower semi-continuous,
and convex functionals on \(X\) and by \(\langle\cdot,\cdot\rangle :X^*\times X\to \R\) we denote the duality pairing. 
The class of convex, proper, lower semi-continuous, and absolutely \(1\)-homogeneous functionals is given by the class of semi-norms on \(X\), cf.~\cite{Bungert2021spectrdec}.
With Assumption \ref{assu:JH} we have that \(J\) is a norm on \(X\).
\begin{definition}[Dual norm]\label{def:dual_norm}
    We denote the dual norm of \(J\) by \(J_{\textrm{dual}}:X^*\to \R\), defined by
    \[J_{\textrm{dual}}(\zeta) \ \coloneqq \ \sup_{u\in X\setminus\{0\}}\frac{\langle \zeta, u\rangle}{J(u)}\,.\]
\end{definition}
A different duality transform is given by the Fenchel conjugate.
\begin{definition}[Fenchel conjugate]\label{def:Fenchel_conj}
    The Fenchel conjugate \(F^*\colon X^*\to\R\) of \(F \in \Gamma_0(X)\) is given by \[F^*(\zeta) \ \coloneqq \ \sup_{u\in X}\langle \zeta, u\rangle - F(u)\,.\]
\end{definition}
The Fenchel conjugate is sometimes denoted as \textit{convex conjugate} or \textit{polar function}.
\begin{definition}[Subdifferential]
    The subdifferential of a convex and proper functional \(F\) is given by the set-valued mapping \(\partial F:X\rightrightarrows X^*\)
    \[\partial F(u) \ \coloneqq \ \left\{\zeta\in X^*\mid \langle\zeta, v-u\rangle + F(u)\leq F(v)\ \forall\, v\in X\right\}.\]
\end{definition}
\noindent
Note that elements of the subdifferential are called subgradients, which are elements in the dual space $X^*$.
A useful relationship is the \textit{Fenchel-Young identity}
\begin{equation}\label{eq:Fenchel_Young_eq}
    \zeta\in \partial F(u) \quad  \Leftrightarrow \quad u\in\partial F^*(\zeta) \quad \Leftrightarrow \quad \langle\zeta,u\rangle \, = \, F(u) + F^*(\zeta).
\end{equation}
Furthermore, for any \(u\in X\) and \(\zeta\in X^*\), the \textit{Fenchel-Young inequality}  \(\langle\zeta,u\rangle \leq F(u) + F^*(\zeta)\) holds.
Let \(J\in \Gamma_0(X)\) and assumed to be absolutely \(1\)-homogeneous.
Then the so-called \textit{Euler identity} holds \cite{YANG2008euler}
\begin{equation}\label{eq:euler_ident}
    J(u) \ = \ \langle\zeta, u\rangle\quad \forall\zeta\in\partial J(u)\,.
\end{equation}
The subdifferential of a norm can be characterized by
\begin{equation}\label{eq:duality_mapping}
    \partial J(u) \ \coloneqq \
        \{\zeta\in X^*\mid \langle \zeta,u\rangle = J(u),\ J_{\textrm{dual}}(\zeta) \leq 1\}\,.
\end{equation}
We call \(\partial\|\cdot\|_X\) the \emph{duality map} from \(X\) to \(X^*\).
Elements in the subdifferential of a norm have dual unit norm, if the argument is nonzero. In other words,
\begin{equation}\label{eq:nonzero_subgradients}
    J_{\textrm{dual}}(\zeta) = 1\,,\quad\text{for } \zeta\in \partial J(u) \text{ with }u\neq 0\,.
\end{equation}

%
%
%
%
\section{Norm-duality perspective on nonlinear eigenproblems}
\label{sec:norm_duality_perspective}

A dual eigenproblem based on dual norms has been formulated in \cite{Bungert_Korolev_infty, tudisco2022nonlinearspectralduality, Schmidt2018}.
We define the dual Rayleigh quotient
\begin{equation*}\label{eq:dual_RQ}
    R_*(\zeta)=\frac{J_{\textrm{dual}}(\zeta)}{\|\zeta\|_{X^*}}\,,
\end{equation*}
as the quotient of the dual norms.
With the dual eigenvalue \(\mu = R_*(\zeta)\) we have the following norm-dual eigenproblem
\begin{equation}\label{eq:dual_eigenproblem}
    \partial J_{\textrm{dual}}(\zeta) \, \cap \, \mu\, \partial\|\zeta\|_{X^*} \ \neq \ \emptyset\,.
\end{equation}
By Bungert and Korolev \cite[Proposition 1.8]{Bungert_Korolev_infty} it follows that the primal and norm-dual problem of the nonlinear eigenproblem are equivalent for \(\zeta\in\partial J(u)\) and \(\mu = \lambda^{-1}\).
The ground-state eigenproblem of minimizing the RQ directly translates to maximizing the dual RQ. It holds that
\begin{equation}\label{eq:dual_growth}
    0<R_*(\zeta)\leq \lambda_{GS}^{-1}\quad \text{for all } \zeta\in X^*\setminus\{0\}\,.
\end{equation}

We state a primal-dual condition of an eigenvector of the functional $J$.
\begin{lemma}[Primal-dual eigenvector condition]\label{lem:prim_dual_EV_cond}
    Let \(\zeta\in\partial \|u\|_X\) and \(u\in\partial J_{{\rm dual}} (\zeta)\). Then, \(u\) is a nonlinear eigenvector of $J$, thus fulfilling \eqref{eq:eigenproblem}.
\end{lemma}
\begin{proof}
    With \(\zeta\in\partial\|u\|_X\) we need to show \(\frac{J(u)}{\|u\|_X}\zeta\in \partial J(u)\).
    Inserting this element in \eqref{eq:duality_mapping} we have to show
    \begin{equation*}
        \langle \frac{J(u)}{\|u\|_X}\zeta, u\rangle = J(u)\quad \text{and}\quad J_{\textrm{dual}}\left(\frac{J(u)}{\|u\|_X}\zeta\right)\leq 1\,,
    \end{equation*}
    where the first part is equivalent to \( \langle\zeta, u\rangle = \|u\|_X\) and holds by the Euler identity \eqref{eq:euler_ident} with \(\zeta\in\partial\|u\|_X\).
    The second claim holds with \(J(u)=1\) and \(J_{\textrm{dual}}(\zeta) = \langle \zeta, u\rangle \leq \|u\|_X\|\zeta\|_{X^*} = \|u\|_X\), where we used \(u\in\partial J_{\textrm{dual}}(\zeta)\), \eqref{eq:nonzero_subgradients}, \eqref{eq:euler_ident}, the Cauchy-Schwarz inequality, and \(\|\zeta\|_{X^*}=1\).
\end{proof}
\subsection{Dual-norm power method}
We propose and analyze a dual-norm power method given by the dual mapping followed by the subdifferential of the dual norm of \(J\).
Let \(u^0\) be nonzero. Then we denote the following iteration scheme as the \textit{dual-norm power method (DPM)}
\begin{align*}\label{eq:DPM}\tag{DPM}
    \zeta^k&\in \partial \|u^k\|_X \, ,\\
    u^{k+1}&\in\partial J_{\textrm{dual}}(\zeta^k) \, .
\end{align*}
A normalization of the iterates, as it is common for inverse power methods, is not needed due to the zero-homogeneity of the subdifferential of the norm.
Indeed, for nonzero elements, the subdifferential of a norm maps to elements with unit dual norm, see \eqref{eq:nonzero_subgradients}.
With Lemma~\ref{lem:prim_dual_EV_cond} it is easy to see that steady states of DPM coincide with nonlinear eigenfunctions.
\begin{lemma}[Monotonicity of the dual-norm power method]\label{lem:monotonie_dpm}
    Let the sequences \((u^k)_{k\in\N}\) and \((\zeta^k)_{k\in\N}\) be given by \eqref{eq:DPM}.
    Then, the iteration scheme increases the dual RQ monotonously in the sense that
    \begin{equation}
        R_*(\zeta^k) \ \leq \ R_*(\zeta^{k+1})\,.
    \end{equation}
\end{lemma}
\begin{proof}
    The iterates \(u^k\) and \(\zeta^k\) are nonzero, since \(\|\cdot\|_X\) and \(J_{\textrm{dual}}(\cdot)\) are norms, \eqref{eq:nonzero_subgradients} holds, and \(u^0\) is nonzero.
    The dual iterates $\zeta^k$ have unit \(\|\cdot\|_{X^*}\)-norm.
    Thus, it suffices to show that \(J_{\textrm{dual}}(\zeta^k)\leq J_{\textrm{dual}}(\zeta^{k+1})\).
    Using the definition of the subdifferential with \(u^{k+1}\in\partial J_{\textrm{dual}}(\zeta^k)\), we get
    \[J_{\textrm{dual}}(\zeta^{k+1}) \ \geq \ \langle \zeta^{k+1}-\zeta^{k}, u^{k+1}\rangle + J_{\textrm{dual}}(\zeta^k)\,.\]
    To conclude the proof, we need to show that
    \begin{equation}\label{eq:positive_diff_dualpairing}
            \langle \zeta^{k+1}-\zeta^{k}, u^{k+1}\rangle \ \geq \ 0\,.
    \end{equation}
    With \(\zeta^{k+1}\in\partial\|u^{k+1}\|_X\) and using the Euler identity \eqref{eq:euler_ident} and the Cauchy-Schwarz inequality we calculate
    \begin{align*}
        \langle \zeta^{k+1}, u^{k+1}\rangle \  = \ \|u^{k+1}\|_X\,,\\
        \langle \zeta^{k}, u^{k+1}\rangle \ \leq \ \|\zeta^{k}\|_{X^*}\|u^{k+1}\|_X \ = \ \|u^{k+1}\|_X\,,
    \end{align*}
    which shows the assertion \eqref{eq:positive_diff_dualpairing} and concludes the proof.
\end{proof} 

We now prove the convergence of the scheme towards a nonlinear eigenfunction of the functional $J$.
Examples to which the requirements apply are given in Remark \ref{rem:DPM_conv_examples}.
\begin{proposition}[Convergence of the dual-norm power method]\label{prop:dpm_conv}
    Let Assumptions \ref{assu:JH}--\ref{assu:coerc} hold, let the embedding from \((X, J(\cdot))\) into \((X, \|\cdot\|_X)\) be compact, let \((X^*, \|\cdot\|_{X^*})\) have the Radon-Riesz property, and let the sequence \((u^k)_{k\in\N}\) be given by \eqref{eq:DPM}.
    Then there exists a subsequence of the iterative scheme which converges towards a nonlinear eigenfunction of $J$.
\end{proposition}
\begin{proof}
    Via the iterative scheme \eqref{eq:DPM} we obtain the sequences \((u^k)_{k\in\N}\subset X\) and \((\zeta^k)_{k\in\N}\subset X^*\) with their mutual relationships \(\zeta^k\in \partial \|u^k\|_X\) and \(u^{k+1}\in\partial J_{\textrm{dual}}(\zeta^k)\).
    For the sake of notational clarity, we will not relabel subsequences in the following.
    
    The proof is structured as follows: we first establish the strong convergence of \((u^k)_{k\in\N}\subset X\) and \((\zeta^k)_{k\in\N}\subset X^*\) in \((X, \|\cdot\|_{X})\) and \((X^*, \|\cdot\|_{X^*})\), respectively. 
    Then, we establish the subgradient relationships \(\bar{\zeta}\in \partial \|\bar{u}\|_{X}\) and \(\bar{u}\in\partial J_{\textrm{dual}}(\bar{\zeta})\) of the limits $\bar{u}$ and $\bar{\zeta}$ from which we conclude the proof by applying Lemma \ref{lem:prim_dual_EV_cond}.

    Based on the facts that \(J_{\textrm{dual}}(\cdot)\) and \(\|\cdot\|_X\) are norms, \(u^0\neq 0\), and with \eqref{eq:nonzero_subgradients} we have that the iterates are nonzero as well with \(\|\zeta^k\|_{X^*}=1\) and \(J(u^k) = 1\).

    We have that \((u^k)_{k\in\N}\) is a bounded sequence in \((X, J(\cdot))\) with \(J(u^k)=1\).
    Since  the embedding is compact by assumption, there exists a convergent subsequence in \((X, \|\cdot\|_X)\) with limit \(\bar{u} \in X\).
    Concerning the dual sequence: \((\zeta^k)_{k\in\N}\) is bounded in \((X^*, \|\cdot\|_{X^*})\) with \(\|\zeta^k\|_{X^*}=1\).
    By the reflexivity of \((X^*, \|\cdot\|_{X^*})\) (Assumption \ref{assu:JH}) we have that there exists a weakly converging subsequence of \((\zeta^k)_{k\in\N}\) converging towards an element, which we denote by \(\bar{\zeta} \in X^*\).
    Passing the limit in the definition of the subdifferential \eqref{eq:duality_mapping} we have that \(\bar{\zeta}\in \partial \|\bar{u}\|_X\), since \((u^k)_{k\in\N}\) converges strongly, \((\zeta^k)_{k\in\N}\) converges weakly, and the duality pairing is continuous with respect to weak convergence in the dual space argument and strong convergence in the primal space argument.
    Thus, from \(\bar{\zeta}\in \partial \|\bar{u}\|_X\) it follows that the limit has unit norm \(\|\bar{\zeta}\|_{X^*}=1\).
    Now with the weak convergence of \((\zeta^k)_{k\in\N}\) in \((X^*, \|\cdot\|_{X^*})\), the Radon-Riesz property of \((X^*, \|\cdot\|_{X^*})\), and \(\|\bar{\zeta}\|_{X^*}=1\) it follows that \((\zeta^k)_{k\in\N}\) converges strongly in \((X^*, \|\cdot\|_{X^*})\) towards \(\bar{\zeta} \in X^*\).

    We will now show that \(\bar{u}\in \partial J_{\textrm{dual}}(\bar{\zeta})\) holds.
    By the dual version of the growth condition, namely \(J_{\textrm{dual}}(\zeta) \leq \frac{1}{\lambda_{GS}}\|\zeta\|_{X^*}\) (see \eqref{eq:growth} and \eqref{eq:dual_growth}), we have that \(J_{\textrm{dual}}\) is continuous on \((X^*, \|\cdot\|_{X^*})\). With the strong convergence of \((\zeta^k)_{k\in\N}\) in \((X^*, \|\cdot\|_{X^*})\), the strong convergence of \((u^k)_{k\in\N}\) in \((X, \|\cdot\|_X)\) we calculate
    \begin{equation*}
        J_{\textrm{dual}}(\eta) \geq \langle \eta-\zeta^k, u^k\rangle +J_{\textrm{dual}}(\zeta^k) \to\langle \eta-\bar{\zeta}, \bar{u}\rangle +J_{\textrm{dual}}(\bar{\zeta}) \quad \text{for all } \eta\in X^*\,,
    \end{equation*}
    and hence it follows \(\bar{u}\in \partial J_{\textrm{dual}}(\bar{\zeta})\).

    We have shown both subdifferential inclusions of the limits \(\bar{\zeta}\in\partial\|\bar{u}\|_X\) and \(\bar{u}\in\partial J_{\textrm{dual}}(\bar{\zeta})\).
    By Lemma \ref{lem:prim_dual_EV_cond} we conclude that \(\bar{u} \in X\) is a nonlinear eigenfunction of the functional $J$.

    Consequently, we have shown the statement that a subsequence of \((u^k)_{k\in\N}\) converges strongly in \((X, \|\cdot\|_X)\) towards a nonlinear eigenfunction.
\end{proof}
\begin{remark}
    This result does not prove the convergence of a subsequence towards a ground-state, but of a subsequence towards an eigenfunction with higher dual RQ value than the initial datum due to the monotonicity established in Lemma \ref{lem:monotonie_dpm}, the strong convergence of a subsequence of \((\zeta^k)_{k\in\N}\) shown in Proposition \ref{prop:dpm_conv}, and the continuity of \(J_{\textrm{dual}}\) on \((X^*, \|\cdot\|_{X^*})\).
\end{remark}
\begin{remark}\label{rem:DPM_conv_examples}
    In the special case of a finite dimensional Euclidean vector space \(X=\R^n\), the compactness and Radon-Riesz property assumptions are fulfilled, so Proposition \ref{prop:dpm_conv} applies to any finite dimensional norm.
    We investigate this application in \Cref{sec:submodular_setfunctions} and \ref{sec:numerical_experiments} in more detail.
    An infinite dimensional example is given by the \(p\)-Laplace eigenproblem with \(X = L^p(\Omega)\), and \(J(u) = \|\nabla u\|_{L ^p(\Omega)}\) if \(u\in W^{1,p}_0(\Omega)\), and $J(u) = + \infty$ otherwise.
    Here, with \(\lambda = \frac{\|\nabla u\|_p}{\|u\|_p}\), the nonlinear eigenproblem \eqref{eq:eigenproblem} is equivalent to
    \begin{equation*}
        \lambda \|u\|_p^{1-p} |u|^{p-2}u \ = \ - \|\nabla u\|_{L ^p(\Omega)}^{1-p} \Delta_p u \quad \Leftrightarrow\quad \lambda^{p} |u|^{p-2}u = -\Delta_p u\,.
    \end{equation*}
    The example of the total variation functional is presented in \Cref{subsec:TV_Example}.
\end{remark}
Before employing the dual-norm power method to the finite dimensional submodular ratio problem of graph cuts, we validate its convergence to an eigenfunction by applying it to the infinite dimensional total variation eigenproblem.
\subsection{Numerical validation}\label{subsec:TV_Example}
With the dual-norm power method we calculate an eigenfunction of the total variation functional.
Let \(1<r<2\) and \(\Omega\subset\R^2\) be a bounded domain.
By \(  \hat{L}^r(\Omega)\) we denote the \(L^r(\Omega)\)-space with zero-mean function.
We define either 
$$J(u)\ \coloneqq\ \begin{cases}
    TV(u)\,,\quad &\text{if }u\in BV(\Omega)\,,\ u=0\text{ on }\partial\Omega\,,\\ +\infty\,,&\text{else,}
\end{cases}$$ in the case of homogeneous Dirichlet boundary conditions or 
$$J(u)\ \coloneqq\ \begin{cases}
    TV(u)\,,\quad &\text{if }u\in BV(\Omega)\cap \hat{L}^1(\Omega)\,,\\ +\infty\,,&\text{else,}
\end{cases}$$
in the case of homogeneous Neumann boundary conditions, where 
\begin{equation*}
    TV(u)\ \coloneqq\ \sup \left\{ \int_\Omega u\cdot\operatorname{div}\varphi\, dx\mid \varphi\in C^{\infty}_c(\Omega),\, \|\varphi\|_\infty\leq 1\right\}
\end{equation*}
defines the total variation functional and \(BV(\Omega)\ \coloneqq \{u\in L^1(\Omega)\mid TV(u)<\infty\}\) is the space of functions with bounded variation.
The embedding from \((\hat{L}^r(\Omega), TV(\cdot))\) into \((\hat{L}^r(\Omega), \|\cdot\|_{L^r(\Omega)})\) is compact in this setting (cf.~\cite[Proposition 2.10]{Bredies2020}) and \(\hat{L}^r(\Omega)\) is uniformly convex and thus has the Radon-Riesz property.
Furthermore, Assumptions \ref{assu:JH}--\ref{assu:coerc} are satisfied.
Hence, we can apply Proposition \ref{prop:dpm_conv}.
The characterization of the dual space of \(BV\) is still an open question, see \cite{inbook} and \cite[Remark 3.12]{Ambrosio_Fusco_Pallara}.
\paragraph{Implementation.}
To approximate the dual norm of \(TV\)
we have to deviate here from the theoretical setting by choosing \(r=2\). (In this case, we do not have a compact embedding anymore, but a continuous one.)
The dual of the total variation norm is approximated with the Meyers G-norm \cite{Meyer2001}.
These two norms coincide for \(\zeta\in \hat{L}^2(\Omega)\) \cite{Kindermann2006} and we have
\begin{equation*}
    \|\zeta\|_{\textrm{G}} = \sup_{u\in BV(\Omega)}\frac{\int_{\Omega}\zeta(x)u(x)\,dx}{TV(u)}\,.
\end{equation*}
The choice of \(r=2\) and working on \(X = X^* =\hat{L}^2(\Omega)\) is justified by the fact that the discrete finite difference spaces are finite dimensional and here the embedding is always compact.
We numerically calculate the subgradient of Meyers G-norm with the level set approach presented in \cite{Kindermann2006}.
We compute a maximum of 10 steps in the fixed point iteration for the calculation of the subgradient of the G-norm and stop early if the relative error in \cite[Eq. (43)]{Kindermann2006} is smaller than \(10^{-6}\).
For the level set scan we use 100 evenly distributed level sets between the maximal and minimal value of the iterate.
We set a maximum of 500 outer iterations of DPM and stop early if two consecutive (binary) images are identical.

\begin{figure}
    \centering
    \includegraphics[width=0.65\linewidth]{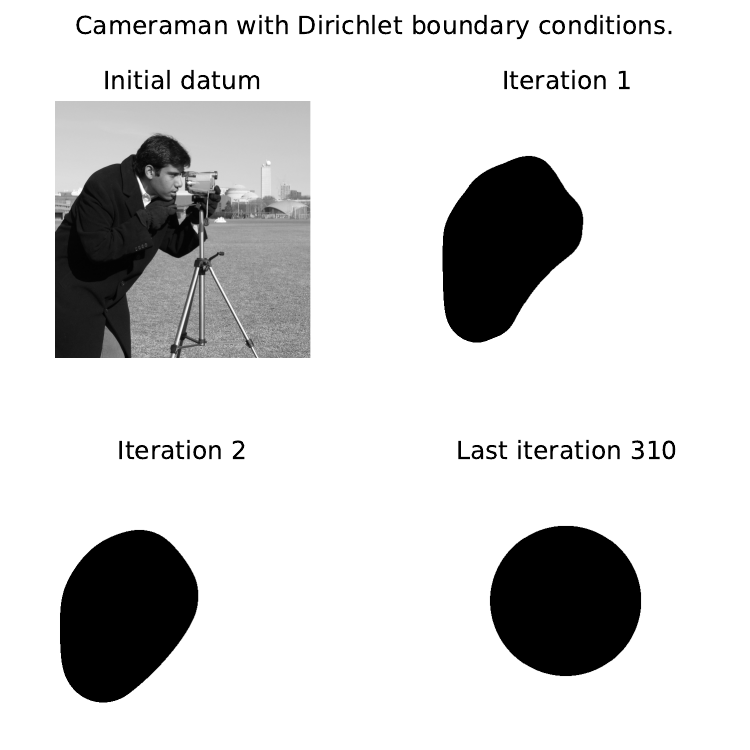}
    \includegraphics[width=0.65\linewidth]{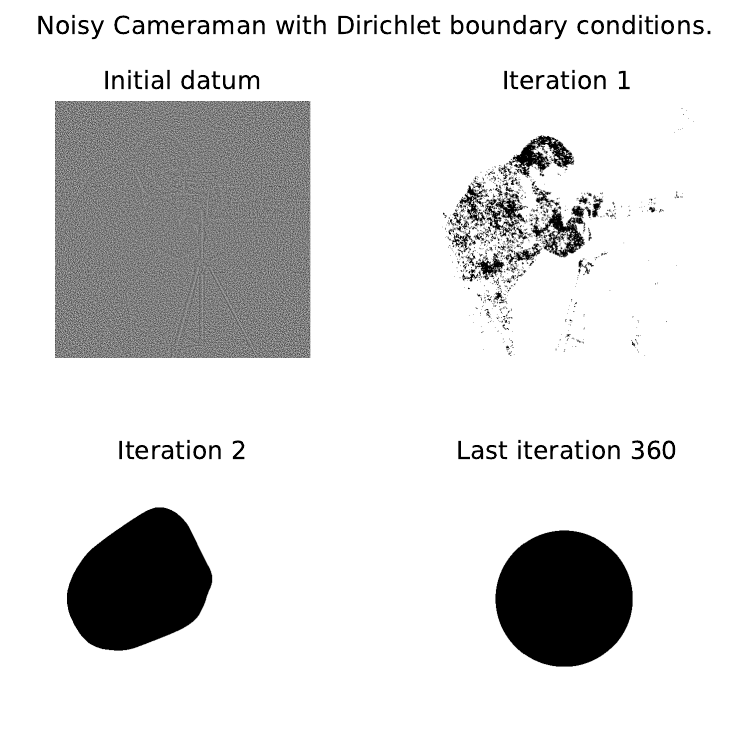}
    \caption{Initial datum (Cameraman test image (top) and subtracted noise residual of the ROF-denoised cameraman image (bottom)). We show the first, second, and last iteration of DPM with Dirichlet boundary conditions. The final datum is a calibrable set \cite[Section 3]{DuvalAujolGousseauTVL1Geom}, i.e., a convex set with bounded curvature, which is a TV eigenfunction \cite{GuyGilboaBook}.}
    \label{fig:Dirichlet_cameraman}
\end{figure}

\paragraph{Numerical experiment.} For the first experiment we initialize DPM with the well-known test image of a cameraman as illustrated in \Cref{fig:Dirichlet_cameraman}.
For the second experiment we degrade the test image with additive Gaussian noise with zero mean and a standard deviation $\sigma = 0.2$ and denoise it via the Rudin-Osher-Fatemi (ROF) variational model by using Chambolle's method \cite{Chambolle2004} implemented in \cite{scikit-image}.
We choose the subtracted noise residual after denoising our initial value.
This datum should have removed the principle \(TV\)-components of the original image \cite{HAITFRAENKEL2021103041}.
Hence, the lack of principle \(TV\)-components in the initial datum makes the task of calculating a \(TV\) eigenfunction with small eigenvalue quite challenging.

\begin{figure}
    \centering
    \includegraphics[width=0.65\linewidth]{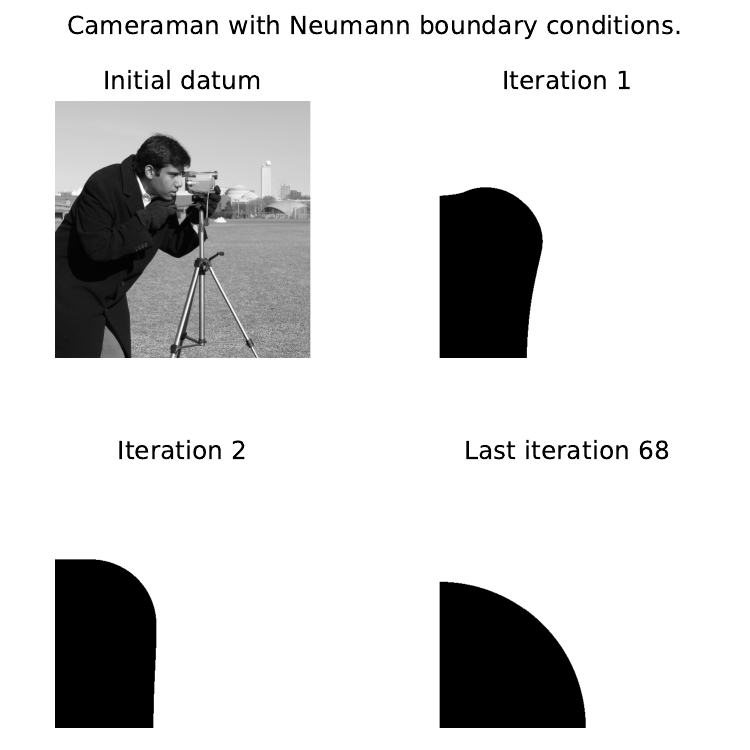}
    \includegraphics[width=0.65\linewidth]{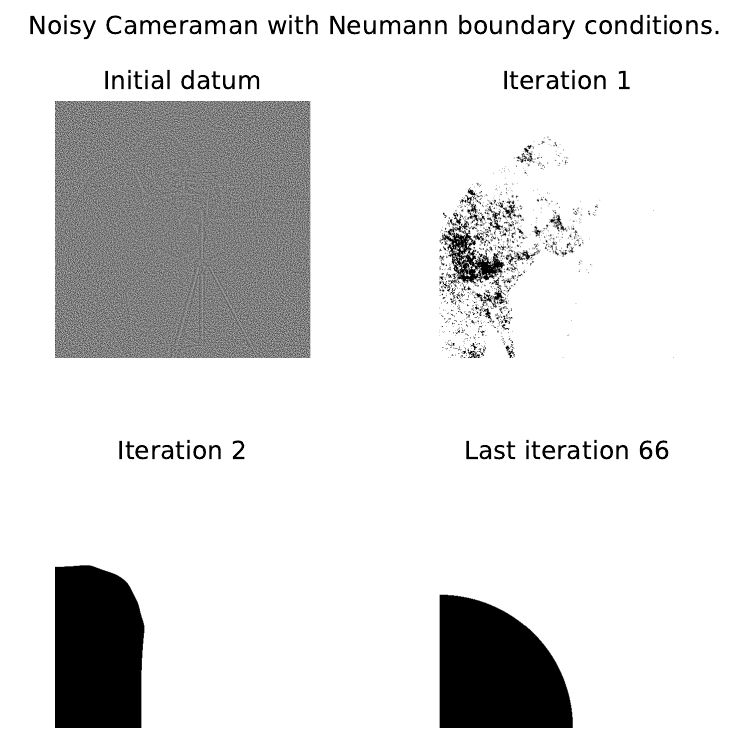}
    \caption{Initial datum (Cameraman test image (top) and subtracted noise residual of the ROF-denoised cameraman image (bottom)). We show the first, second, and last iteration of DPM with Neumann boundary conditions. The (outer) boundary does not count towards the perimeter of the calibrable set.}
    \label{fig:Neumann_cameraman}
\end{figure}

We perform the two experiments with both zero-Dirichlet boundary conditions and zero-Neumann boundary conditions.
The results are depicted in \Cref{fig:Dirichlet_cameraman} for homogeneous Dirichlet boundary conditions and in \Cref{fig:Neumann_cameraman} for homogeneous Neumann boundary conditions.
\paragraph{Discussion.}
The proposed DPM converges within the maximum number of outer iterations, namely (\(\approx 66-360\)).
In the experiments with the noise residual after subtraction of the ROF-denoised image, we can see that DPM reconstructs the overall structure of the original test image from this residual already with only one iteration.
This is expected, since the subdifferential of Mayers G-norm also achieves this \cite{Kindermann2006}.
More importantly for us, the experiment shows the robustness of the method in the sense that the DPM can still recover a principal eigenfunction of total variation although most of the principal components are removed from the initial datum.
%
%
%
\section{Application to submodular set functions}
\label{sec:submodular_setfunctions}
%
%
%
Minimizing ratios of set functions arises naturally in graph partitioning \cite{WeiChengRatioCutHierarchicalDesigns, ShiMalik2000}, clustering \cite{vonLuxburg2007, Hein_Buehler, Hein_Setzer_2011}, and community detection \cite{Leskovec2009, FORTUNATO201075}.
The classical \emph{Cheeger cut} \cite{Chung1996} and related problems on a weighted, connected, and undirected graph $\G = (\V, \Ec, w)$ seek a partition $S \cup \bar S = V$ that minimizes
\begin{equation}
  \label{eq:cheeger}
  h(\G) \coloneqq \inf_{\emptyset \neq S \subsetneq V}
  \frac{\mathrm{cut}(S, \bar S)}{H(S)},
\end{equation}
where $\mathrm{cut}(S,\bar S)= \sum_{i \in S, j \notin S} w_{ij}$ is the total weight of edges crossing the partition and \(H(S)\) is a balancing term.
For example \(H(S) = \min(\vol S, \vol \bar S)\), where $\vol S = \sum_{i \in S} d_i$ with \(d_i=\sum_j w_{ij}\) is the weighted degree sum, for the Cheeger cut.
Problem~\eqref{eq:cheeger} is NP-hard in general \cite{Wagner1993}, yet its continuous relaxation via the \emph{graph $1$-Laplacian} provides an exact formulation \cite[Theorem~3.1]{Hein_Setzer_2011}.
The so-called \textit{Lovász extension} of the submodular cut and certain choices of balancing terms yield norms in the continuous space, see Proposition \ref{prop:lovasz_porperties}.

In this section we employ the formalism of the dual-norm power method to approximate a solution of the partitioning problem \eqref{eq:cheeger} and its related problems. 
We start by recalling submodular set functions, their continuous Lovász extension, the condition when this extension yields a norm, and the characterization of the dual norm.
We then employ the dual-norm power method to the minimization problem of ratios of submodular, symmetric, positive, and normalized set functions.
 
\subsection{Submodular set functions and their Lov\'{a}sz extensions}
\label{subsec:lovasz}
In this section we follow \cite{Lovasz1983, Rockafellar1970convana, Bach2013}.
Let $V = \{1, \ldots, N\}$ and $2^V$ be its power set.
We denote discrete set functions on \(2^V\) with capital letters, for example $F$ or $H$, and we denote continuous functions on \(\R^N\) with small letters, for example $f$ or $h$.
We start with the essential definitions of this section, i.e., submodular set functions and the continuous Lovász extension.
\begin{definition}[Submodular set function]
  A set function $F \colon 2^V \to \R$ is \emph{submodular} if $F(A) + F(B) \geq F(A \cup B) + F(A \cap B)$ for all $A, B \subseteq V$.
  It is \emph{symmetric} if $F(S) = F(V \setminus S)$ for all \(S\subseteq V\), \emph{positive} if $F(S) \geq 0$ for all \(S\subseteq V\), and \emph{normalized} if $F(V) = 0$.
\end{definition}
\begin{definition}[Lov\'{a}sz extension]
    For $F$ with $F(\emptyset)=0$ and $u \in \R^N$, let $\pi$ sort $u$
    increasingly, i.e., $u_{\pi(1)} \leq \cdots \leq u_{\pi(N)}$, and set
    $S_k = \{ \pi(k), \ldots, \pi(N) \}$ for $k = 1, \ldots, N$
    (such that $S_1 = V$ and $S_N = \{\pi(N)\}$).
    The \emph{Lov\'{a}sz extension} of $F$ is
    \begin{equation}
        \label{eq:lovasz}
        f(u) = \sum_{k=1}^{N-1} F(S_{k+1})\bigl(u_{\pi(k+1)} - u_{\pi(k)}\bigr) + F(V)\, u_{\pi(1)}\,.
    \end{equation}
\end{definition}
The Lovász extension is a continuous relaxation of a set function.
Our analysis relies on the following assumptions on such a set function.
\begin{assumption}
  \label{ass:main}
  $F : 2^V \to \R_{\geq 0}$ is submodular, symmetric, positive, and $F(\emptyset) = F(V) = 0$.
\end{assumption}
The canonical example of a set function satisfying Assumption~\ref{ass:main} is the graph cut: $F(S) = \mathrm{cut}(S, \bar S) = \sum_{i \in S, j \notin S} w_{ij}$.
Under Assumption~\ref{ass:main}, $F(V) = 0$ holds, so the last term in \eqref{eq:lovasz} vanishes.
Furthermore, we have the following properties.
\begin{proposition}[Properties of $f$]
  \label{prop:lovasz_porperties}
  Let $F$ satisfy Assumption~\ref{ass:main}. Then the continuous Lovász extension $f$ of $F$ is
  \begin{enumerate}[label=(\roman*)]
    \item convex and piecewise linear;
    \item positively $1$-homogeneous: $f(\alpha u) = \alpha f(u)$ for all $\alpha \geq 0$;
    \item even: $f(-u) = f(u)$;
    \item translation invariant: $f(u + c\one) = f(u)$ for all $c \in \R$,
          so $\ker(f) \supseteq \mathrm{span}(\one)$;
    \item a semi-norm on $\R^N$.
  \end{enumerate}
\end{proposition}
\begin{proof}
  Properties (i)--(iv) are standard, see \cite{Lovasz1983, Bach2013}. Property
  (v) follows from the previous ones (i)--(iii): The convexity and positive $1$-homogeneity give subadditivity,
  and (iii) gives $f(-u) = f(u) \geq 0$, i.e., the positivity.
\end{proof}
 
\begin{remark}\label{rem:nullspace_graphcut}
  Let $F$ satisfy Assumption~\ref{ass:main}. Then $\ker(f)$ may be larger than $\mathrm{span}(\one)$.
  For the graph cut example, $\ker(f)$ equals the linear span of the characteristic vectors
  of the connected components of the graph. Thus, on a connected graph the equality $\ker(f) = \mathrm{span}(\one)$
  holds exactly.
\end{remark}
 
Since the Lovász extension $f$ of a submodular set function satisfying Assumption~\ref{ass:main} is a semi-norm, it is a norm on the quotient space
\begin{equation}
  \Xspace \coloneqq \R^N / \ker(f)
  \;\cong\; (\ker f)^\perp,
\end{equation}
where we represent each equivalence class by its orthogonal projection onto $(\ker(f))^\perp$.
The dual space is
\begin{equation}
  \Yspace \coloneqq \Xspace^* \cong
  \bigl\{ \zeta \in \R^N \mid \inner{\zeta}{w} = 0\;\forall w \in \ker f \bigr\}
  = (\ker f)^\perp.
\end{equation}
Hence, $\Xspace \cong \Yspace \cong (\ker f)^\perp$ as vector spaces.
 
The key structural result is that the Lov\'{a}sz extension is the
\emph{support function} of the \emph{base polytope} of $F$, which we will introduce in the following.

\begin{definition}[Support function]
    The \emph{support function} \(\sigma_C:\R^N\to \R\) of a convex set \(C\) in \(\R^N\) is defined by
    \[\sigma_C(u) \ = \ \sup_{\zeta\in C}\,\langle \zeta, u\rangle\,.\]
\end{definition}
 
\begin{definition}[Base polytope]
  \label{def:base_polytope}
  The \emph{base polytope} of $F$ is
  \begin{equation}
    \label{eq:base_polytope}
    \BP \coloneqq \Bigl\{ \zeta \in \R^N \mid
      \textstyle\sum_{i \in S} \zeta_i \leq F(S)\;\forall\, S \subseteq V,\quad
      \textstyle\sum_{i=1}^N \zeta_i = F(V) \Bigr\}.
  \end{equation}
\end{definition}
Under Assumption~\ref{ass:main}, $F(V) = 0$ so \(\mathrm{span}(\one)\notin \BP\). Further, $\BP \subset \Yspace$ and \(\BP\) is a closed convex polytope containing the origin, because \(F(S) \geq 0\) for all \(S\subseteq V\). 
\begin{theorem}[Lov\'{a}sz \cite{Lovasz1983}]
  \label{thm:lovasz_support} Let \(F\) be a submodular set function such that \(F(\emptyset)=0\). Let \(f\) be the continuous Lovász extension of \(F\). Then
  $f$ is the support function of $\BP$, i.e.,
  \begin{equation}
    \label{eq:f_support}
    f(u) \ = \ \sup_{\zeta \in \BP} \inner{\zeta}{u} \qquad \text{for all } u \in \R^N.
  \end{equation}
  The supremum is attained and $\partial f(u) = \argmax_{\zeta \in \BP}\inner{\zeta}{u}$.
\end{theorem}
\begin{proof}
    See \cite[Proposition 3.2 (b)]{Bach2013}.
\end{proof}
\begin{remark}\label{rem:greedy_algo}
    A maximizer $\zeta^* \in \partial f(u)$ is given by
    \begin{equation}
      \label{eq:greedy_vertex}
      \zeta^*_{\pi(k)} \ = \ F(S_k) - F(S_{k+1}), \qquad k = 1, \ldots, N,
    \end{equation}
    with $S_{N+1} = \emptyset$, see \cite[Section 3.2]{Bach2013}. This can be verified with an equivalent definition to \eqref{eq:lovasz} which is given by
    \begin{equation*}
        f(u) \ = \ \sum_{k=1}^{N-1} \bigl(F(S_{k}) - F(S_{k+1})\bigr)u_{\pi(k)} + F(S_N)u_{\pi(N)}\,.
    \end{equation*}
    A greedy algorithm, e.g., cf.~\cite{Edmonds1971-fc}, computes a maximizer $\zeta^* \in \partial f(u)$
    in $O(N \log N)$ by sorting $u$ as $u_{\pi(1)} \leq \cdots \leq u_{\pi(N)}$.     
\end{remark}
We see that the Lovász extension written as the support function of the base polytope shares the same structure as a dual norm \(\|\cdot\|_{\textrm{dual}} \coloneqq \sup_{\|\zeta\|\leq 1}\langle \zeta, u\rangle\).
In order to prove that the base polytope is the unit circle of the dual norm of \(f\), we have to introduce the necessary notion from convex analysis, see \cite{Rockafellar1970convana}.
\begin{definition}[Polar of a convex set]\label{def:polar_convex_Set}
    The set \(C^\circ\) is the closed convex set given by
    \begin{align*}
        C^\circ \ &= \ \{\eta\in\R^N \mid \sigma_C(\eta)-1\le 0\}\\
        &= \ \{\eta\in\R^N\mid\langle\eta, u\rangle \le 1\, \forall u\in C\}\,.
    \end{align*}
    The set \(C^\circ\) is called the \emph{polar} of \(C\).
\end{definition}
 \begin{definition}[Gauge function]\label{def:gauge_function}
    The \emph{gauge function} \(\gamma_C:\R^N\to \R\) of a nonempty convex set \(C\) in \(\R^N\) is defined by
    \[\gamma_C(u) \ = \ \inf\{t \ge 0\mid u\in t C\}\,.\]
\end{definition}
The gauge function is sometimes also called \textit{Minkowski functional}.
The duality of gauge functions and support functions, as well as the polar duality is captured in the following theorem.
\begin{theorem}[Polar duality]\label{thm:polar_duality}
    Let \(C\) be a closed convex set containing the origin. The polar \(C^\circ\) is then another closed convex set containing the origin, and it holds that \(C^{\circ\circ} =C\). The gauge function of \(C\) is the support function of \(C^\circ\). From a dual perspective, the gauge function of \(C^\circ\) is the support function of \(C\).
\end{theorem}
\begin{proof}
    See \cite[Theorem 14.5]{Rockafellar1970convana}.
\end{proof}
By Theorem \ref{thm:lovasz_support} we have that the Lovász extension is the support function of the base polytope. Theorem \ref{thm:polar_duality} now identifies the Lovász extension as the gauge of the polar of the base polytope. Recall Definition \ref{def:dual_norm}.
\begin{proposition}[Characterization of the dual norm]
  \label{prop:dual_gauge}
  Let \(F\) satisfy Assumption~\ref{ass:main} and let \(f\) be the Lovász extension of \(F\). Then
  for $\zeta \in \Yspace$ it holds that
  \begin{equation}
    \label{eq:dual_gauge}
     f_{{\rm dual}} (\zeta) \ = \ \sup_{u \in \BP^\circ} \inner{\zeta}{u}\,.
  \end{equation}
\end{proposition}
 
\begin{proof}
  Since the base polytope (Definition \ref{def:base_polytope}) of \(F\) is a convex closed set containing the origin, its gauge is the support function of the polar of \(C^\circ\) by the polar duality Theorem \ref{thm:polar_duality}.  By Definition \ref{def:polar_convex_Set}
  the polar of the base polytope is
  \begin{equation}\label{manN}
      \BP^\circ \ = \ \{u \mid \inner{\eta}{u} \leq 1\;\forall \eta \in \BP\} \ = \ \{u\mid  \sup_{\eta \in \BP}\inner{\eta}{u}\leq 1\} \ = \ \{u \mid f(u) \leq 1\}\,,
  \end{equation}
  for which we used Theorem \ref{thm:lovasz_support} stating that $f(u) = \sup_{\eta \in \BP}\inner{\eta}{u}$.
  By Definition \ref{def:dual_norm} of the dual norm we have that
  \begin{equation*}
      f_{\textrm{dual}}(\zeta) = \sup_{f(u) \leq 1} \inner{\zeta}{u} = \sup_{u \in \BP^\circ} \inner{\zeta}{u}\,,
  \end{equation*}
where we used \eqref{manN}.
\end{proof}
Via Proposition~\ref{prop:dual_gauge} we know that the dual norm is the support function of the polar of the base polytope. By Theorem \ref{thm:polar_duality} we have equivalently that the dual norm is the gauge of the base polytope.
This gauge characterization directly yields a linear program for calculating \(f_{\textrm{dual}}\) via
\begin{equation}
  \label{eq:dual_lp_gauge}
  f_{\textrm{dual}}(\zeta) \ = \ \sup_{u\in \BP^\circ}\langle\zeta, u\rangle \ = \ \min\{t \geq 0\mid \sum_{i \in S} \zeta_i \leq t\cdot F(S) \ \forall\, S \subseteq V \}\,.
\end{equation}
A subgradient of the dual norm is again given by a maximizer of the support function and we have that \(\partial f_{\textrm{dual}}(\zeta) = \argmax_{ f( u) \leq 1} \inner{\zeta}{ u} \subset \Xspace\), where we again used \eqref{manN}.

\subsection{Dual-norm power method for submodular set functions}
Let $f$ and $h$ be Lovász extensions of two submodular functions \(F\) and \(H\), respectively, satisfying
Assumption~\ref{ass:main}.
The ratio minimization problem over non-trivial subsets can be formulated as
\begin{equation}
  \label{eq:ratio_min}
  \inf_{\emptyset \neq S \subsetneq V} \frac{F(S)}{H(S)}.
\end{equation}
An instance of this minimization problem is given by \eqref{eq:cheeger}.
In \cite{Hein_Setzer_2011} it has been shown that its continuous relaxation on $\R^N$ is the nonlinear Rayleigh quotient (RQ) 
\begin{equation}\tag{RQ}
  \label{eq:rayleigh}
  \lambda_{GS} \ = \ \inf_{u \in \R^N \setminus \{0\}} \frac{f(u)}{h(u)}.
\end{equation}
In finite dimensions, \(f\) and \(h\) satisfy Assumptions \ref{assu:JH}--\ref{assu:coerc} after passing to the quotient spaces and if the submodular functions \(F\) and \(H\) satisfy Assumption~\ref{ass:main}.
Thus, we can employ the dual-norm power method formalism to approximate a solution of \eqref{eq:ratio_min} and \eqref{eq:rayleigh}.
\begin{corollary}[DPM for submodular set functions]\label{corollary:dpm_for_submodularsetfunctions}
    Let \(F\) and \(H\) satisfy Assumption \ref{ass:main} and let \(f\) and \(h\) be their respective Lovász extensions. Then the dual-norm power method \eqref{eq:DPM} for the ratio of submodular set functions reads as
    \begin{align*}
        \zeta^k &\in \argmax_{\zeta\in \mathcal{B}(H)}\langle \zeta, u^k\rangle \ = \ \partial h(u^k)\\
        u^k &\in \argmax_{u\in \mathcal{B}(F)^\circ}\langle \zeta^k,u\rangle \ = \ \partial f_{{\rm dual}}(\zeta^k)\,.
    \end{align*}
    It involves one gradient evaluation via a greedy algorithm and solving one linear program \eqref{eq:dual_lp_gauge} in every iteration. A subsequence of the iterates \((u^k)_{k\in\N}\) converges strongly towards a nonlinear eigenfunction of \(f\) and increases the dual Rayleigh quotient monotonically.
\end{corollary}
%
%
\section{Numerical experiments: graph 1-Laplacian clustering}
\label{sec:numerical_experiments}
%
%
This section applies the dual-norm power method \eqref{eq:DPM} to the balanced graph cut problem \eqref{eq:cheeger}, and compares it against the inverse power method (IPM) of Hein and Bühler \cite{Hein_Buehler}.
We perform three experiments. The first experiment is on two small Benchmark graphs (\Cref{subsec:small_benchmark_graphs}), the second investigates the influence of increasing graph sizes (\Cref{subsec:graph_scaling}), and the third experiment repeats the second one on unweighted graphs (\Cref{subsec:unweighted_graph}).

Let $\G = (\V, \Ec, w)$ be a weighted, connected, and undirected graph. It is well known that the Lovász extension of the graph cut function is given by the weighted total variation \cite{Buehler_2014}
\begin{equation*}
    f(u) \: = \: \sum_{(i,j)\in\Ec}w_{i,j}|u_i-u_j| \: = \: \|WBu\|_1\,,
\end{equation*}
where \(W = \operatorname{diag}(w_e)\) is the diagonal weight matrix and \((Bu)_e = u_i-u_j\) for each edge \(e=(i,j)\). We recall from Remark \ref{rem:nullspace_graphcut} that constant functions are in the null space of \(f\), since the graph is assumed to be connected.
We perform our experiments with three different balancing functions \cite{vonLuxburg2007, Hein_Setzer_2011}. All balancing functions are symmetric, non-negative, and satisfy \(H(\emptyset)=H(V)=0\) as required by Assumption~\ref{ass:main}.
\begin{itemize}
  \item \textbf{Cheeger cut (CC):} \(H_{\mathrm{CC}}(S) = \min(\vol S, \vol \bar S)\),
        with \(\vol S = \sum_{i\in S} d_i\), \(d_i=\sum_j w_{ij}\),
  \item \textbf{Ratio cut (RC):} \(H_{\mathrm{RC}}(S) = |S|\,|\bar S|\), where \(|\cdot|\) denotes the cardinality of the set,
  \item \textbf{Normalized cut (NC):} \(H_{\mathrm{NC}}(S) = \vol S \cdot \vol \bar S\).
\end{itemize}
The subgradient of the Lovász extension of these balancing functions will be computed with a greedy algorithm, see Remark \ref{rem:greedy_algo}. 

For the IPM we use the primal-dual hybrid gradient method (PDHG) to solve the inner problem of the inversion analogously to the work of Hein and Setzer \cite{Hein_Setzer_2011}. We note that RatioDCA, the extension of IPM to set functions and their continuous relaxation (i.e., differences of convex functions), analyzed in \cite{Hein_Setzer_2011}, breaks down to the IPM, since the total variation is convex and \(H\) is assumed to be submodular. We recall DPM and IPM in \Cref{alg:DPM} and \Cref{alg:IPM_RatioDCA} and briefly compare them.

\begin{algorithm}
\caption{Dual-Norm Power Method}\label{alg:DPM}
\begin{algorithmic}
\Require $u^0\in \R^N$, \(B\in \R^{|\Ec|\times N}\), \(W\in \R^{|\Ec|\times |\Ec|}\), \(H:2^N\to\R_{\geq0}\)
\State $k =0$
\While{$k <$ max outer iteration}
    \State $\zeta^k \gets \partial h(u^k)$ \Comment{Calculate the subgradient with the greedy algorithm}
    \State \(u^{k+1} \gets \partial (\|WB\cdot\|_1)_{\textrm{dual}}(\zeta^k)\) \Comment{Solve the inner LP problem}
    
    \State \(k\gets k+1\)
\EndWhile
\end{algorithmic}
\end{algorithm}
\begin{algorithm}
\caption{Inverse Power Method}\label{alg:IPM_RatioDCA}
\begin{algorithmic}
\Require $u^0\in \R^N$, \(B\in \R^{|\Ec|\times N}\), \(W\in \R^{|\Ec|\times |\Ec|}\), \(H:2^N\to\R_{\geq0}\)
\State $k =0$
\While{$k <$ max outer iteration}
    \State $\zeta^k \gets \partial h(u^k)$ \Comment{Calculate the subgradient with the greedy algorithm}
    \State \(u^{k+1} \gets \argmin_{\|u\|_2\leq 1} \|WBu\|_1 - R(u^k)\inner{\zeta^k}{u}\) \Comment{Solve the inner problem with PDHG}
    \State \(k\gets k+1\)
\EndWhile
\end{algorithmic}
\end{algorithm}
We see that the two approaches differ only on the inner problem.
We note that the dual-norm power method solves the inner problem exactly and the only hyperparameter is the maximum number of outer iterations.
In contrast, IPM has additional hyperparameters, i.e., the maximum number of inner iterations, the accuracy to which the inner problem is solved, and a general choice of the inner solver.
\paragraph{Intuition behind one DPM step.}
The dual norm is the supremum over the quotient of the inner product and the primal norm. The dual norm's subgradient is this quotient's maximizer. Inserting the submodular graph cut function in this quotient yields
\begin{equation}\label{eq:graphcut_inner_DPM}
    \max_{S\subseteq V}\,\frac{\zeta(S)}{\operatorname{cut(S,\bar{S}})}\,,
\end{equation}
where \(\zeta(S) = \sum_{i\in S}\zeta_i\).
Over all subsets \(S\), the subgradient maximizes the \(\zeta\)-mass per cut. For a given mass distribution \(\zeta\), one dual norm steps yields a smallest graph cut search over all bipartitions induced by \(S\). The weight of the mass \(\zeta\) for a given cut \(u\) is distributed according to the subgradient of the extension of the balancing function \(H\).
\paragraph{Solving the inner LP.}

Recall that the graphs weight matrix \(W\) is diagonal and that the \(\ell^1\)-norm is the dual norm of the infinity norm. We calculate the base polytope of the weighted total variation
\begin{equation*}
    TV(u) \: = \: \|WBu\|_1 \: = \: \sup_{\|\zeta\|_\infty\leq 1}\inner{\zeta}{WBu} \: = \: \sup_{\|\zeta\|_\infty\leq 1}\inner{B^TW\zeta}{u}\,.
\end{equation*}
The weighted total variation is the support function of the base polytope \(\mathcal{B}(\operatorname{cut}) = B^TW [-1, 1]^{|\Ec|}\), where \(|\Ec|\) is the number of edges.
Following the LP characterization of the dual norm \eqref{eq:dual_lp_gauge} we have
\begin{align}\label{eq:LP_dual_norm_tv}
    TV_{\textrm{dual}}(\zeta) \: &= \: \min\{t\geq 0\mid \zeta\in t \mathcal{B}(\operatorname{cut})\} \notag\\
    &= \:\min\{t\geq 0\mid \text{where }u\in \R^{|\Ec|} \text{ satisfies } B^TWu \: = \:\zeta,\ -t\leq u_i \leq t,\ 1\leq i\leq|\Ec|\}\,.
\end{align}
The subgradient of \(TV_{\textrm{dual}}\) is given by the minimal \(u\) satisfying the constraints.
With the base polytope of the cut function we reduce the number of constraints from \(2^N\) in \eqref{eq:dual_lp_gauge} to only \(N+2|\Ec|\), where \(|\Ec|\) is the number of edges.

The LP \eqref{eq:LP_dual_norm_tv} can be further rewritten as a \emph{min-congestion flow} solving \eqref{eq:graphcut_inner_DPM} by introducing the flow variable \(q=Wu\) and with the identity \(t = \|u\|_\infty=\max_{e\in\Ec}|u_e|\)
\begin{equation}
    \label{eq:LP_dual_norm_tv_flow}
    TV_{\textrm{dual}}(\zeta) \: = \: \min_{q\in \R^{|\Ec|}}\max_{e\in\Ec}\frac{|q_e|}{w_e}  \quad \text{s.t.}\quad   B^Tq = \zeta\,.
\end{equation}

The min-congestion flow routes the demand \(\zeta\) through the graph \(\G\), seeking the smallest uniform scaling $t$ of those capacities at which routing becomes feasible.
For fixed $t$, feasibility of routing $\zeta$ with capacities $t \cdot w_e$ is decided by a single maximum-flow computation by adding a super-source node and a super-sink node, who connect to the supply and demand nodes respectively \cite{AhujaMagnantiOrlin1993}. 
The optimal $\hat{t}$ is then found by binary search on $t$, using this max-flow feasibility test as the decision oracle at each candidate \cite{GarfinkelRao1971}. 
In our experiments, this was more efficient on large sparse graphs than inserting the formulation \eqref{eq:LP_dual_norm_tv} in a LP solver directly.
\subsection{Small benchmark graphs}\label{subsec:small_benchmark_graphs}
We apply both approaches, the IPM and DPM, with the three balancing functions to the popular two-moons graph \cite{scikit-learn} and a small stochastic block model (SBM) graph, where we can calculate the optimal ground truth cuts on the latter with brute force.

The two-moons graph is generated with $160$ nodes per moon shape. The nodes are placed evenly spaced on the two half circles \((\cos(t), \sin(t))\) and \((1 - \cos(t), 0.5 - \sin(t))\) for \(t\in [0,\pi]\). Each point is then perturbed by additive isotropic Gaussian noise with zero mean and standard deviation of \(0.13\). The edges are built by an unweighted, symmetrized 8-nearest-neighbor graph with respect to the Euclidean distance, where nodes $i$ and $j$ are connected if either is among the $8$ nearest neighbors of the other.

The stochastic block model graph has $20$ nodes, consisting of two communities with $10$ nodes each, and an intra-community connection probability of $75\%$ and an inter-community connection probability of $12\%$. Every edge has a random weight drawn from a uniform distribution between 0 and 1.
Both generated graphs are connected, the two-moons graph by construction and the SBM graph randomly.

\begin{figure}
    \centering
    \includegraphics[width=0.95\linewidth]{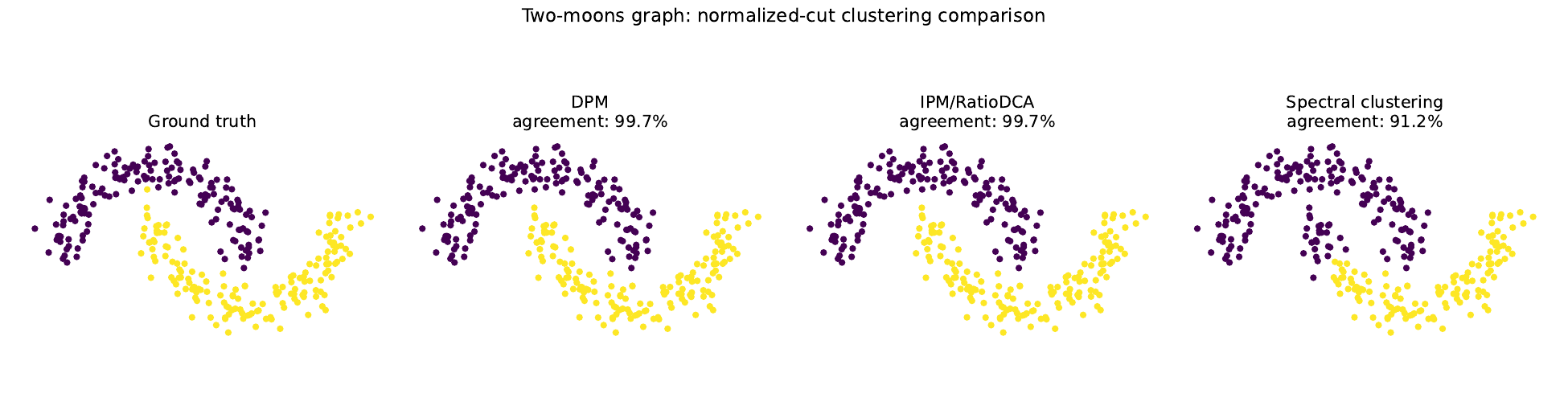}
    \caption{From left to right: ground truth generated partition, normalized cut calculated with DPM, normalized cut calculated with IPM, normalized cut calculated with 2-spectral clustering \cite{ShiMalik2000, vonLuxburg2007}. We do not expect the ground truth and the normalized cut to agree.}
    \label{fig:two_moon_graph}
\end{figure}

All experiments are performed $10$ times with the same random initial guesses for DPM and IPM. To compare the two methods, we state the minimum and maximum number of outer iterations, the mean measured time in seconds \(\pm\) standard deviation, the smallest achieved RQ-value out of the ten restarts and how often this value got achieved (written in brackets). The results for the two-moons experiment are summarized in \Cref{tab:two_moon_comparison} and for the SBM graph in \Cref{tab:SBM_GT_comparison}. A visualiztion on the two-moon graph of an exemplary resulting normalized cut partitioning of DPM, IPM, and 2-spectral clustering is given in \Cref{fig:two_moon_graph}.
%
\begin{table}[htbp]
\centering
\footnotesize
\caption{Results of the two-moons graph experiment.}
\label{tab:two_moon_comparison}
\begin{tabular}{l|ccc|ccc}
\toprule
 & \multicolumn{3}{c|}{\textbf{DPM}} & \multicolumn{3}{c}{\textbf{IPM}} \\
\cmidrule(lr){2-7}
 & Outer iter. & Time [s] & RQ-value & Outer iter. & Time [s] & RQ-value \\
\midrule
\textbf{CC} & \(2 - 3\) & \(0.044\pm0.010\) & \(2.2 \times 10^{-3} - (6)\) & \(5 - 7\) & \(0.302\pm0.043\) & \(2.2 \times 10^{-3} - (7)\) \\
\textbf{RC} & \(2 - 3\) & \(0.045\pm0.011\) & \(8.1 \times 10^{-5} - (6)\) & \(4 - 7\) & \(0.283\pm0.051\) & \(8.1 \times 10^{-5} - (7)\) \\
\textbf{NC} & \(2 - 3\) & \(0.045\pm0.012\) & \(2.3 \times 10^{-6} - (5)\) & \(4 - 7\) & \(0.265\pm0.055\) & \(2.3 \times 10^{-6} - (6)\) \\
\bottomrule
\end{tabular}
\end{table}
\begin{table}[htbp]
\centering
\footnotesize
\caption{Results of the SBM graph experiment. The ground truth RQ values are \(0.134586\) for CC, \(0.053053\) for RC, and \(0.003165\) for NC.}
\label{tab:SBM_GT_comparison}
\begin{tabular}{l|ccc|ccc}
\toprule
 & \multicolumn{3}{c|}{\textbf{DPM}} & \multicolumn{3}{c}{\textbf{IPM}} \\
\cmidrule(lr){2-7}
 & Outer iter. & Time [s] & RQ-value & Outer iter. & Time [s] & RQ-value \\
\midrule
\textbf{CC} & \(2 - 4\) & \(0.007\pm0.002\) & \(0.1346 - (10)\) & \(1 - 6\) & \(0.029\pm0.023\) & \(0.1346 - (5)\) \\
\textbf{RC} & \(2 - 5\) & \(0.006\pm0.002\) & \(0.0531 - (7)\) & \(2 - 4\) & \(0.032\pm0.021\) & \(0.0531 - (7)\) \\
\textbf{NC} & \(2 - 4\) & \(0.006\pm0.002\) & \(3.2 \times 10^{-3} - (9)\) & \(2 - 4\) & \(0.041\pm0.015\) & \(3.2 \times 10^{-3} - (7)\) \\
\bottomrule
\end{tabular}
\end{table}
\paragraph{Discussion.}
On the two-moons graph both methods reach the same RQ-values, as we can see in \Cref{tab:two_moon_comparison}.
IPM reaches these values more reliably, i.e., once more per balancing function.
DPM needs less outer iterations ($2-3$ instead of $4-7$) and is overall significantly faster.
On the small SBM graph both methods match the ground truth cut values as can be seen in \Cref{tab:SBM_GT_comparison}, so a ground-state eigenvector was computed by both methods. In this experiment, DPM reaches a ground-state more reliably than IPM and is again significantly faster, but with a comparable number of outer iterations.
Overall we observe in these two experiments that DPM outperforms IPM in general, since it reaches comparable results in faster time.
\paragraph{Implementation details.}
The maximal outer iterations of DPM are set to 60 and we stop early if the partition induced by two consecutive iterates \(u^k\) is identical. This is a legit stopping criterion, since the inner steps of the iteration are computed exactly.
We use the LP solver \eqref{eq:LP_dual_norm_tv} for the SBM experiment and we employ the flow based solver \eqref{eq:LP_dual_norm_tv_flow} for the two-moons experiment.
For the IPM method we use a maximum of $150$ outer iterations and stop early if the RQ of two consecutive steps is less than \(10^{-8}\) or the induced partition by two consecutive iterates \(u^k\) is identical. The inner convex problem of IPM is solved with PDHG until the norm of two consecutive iterates is less than \(10^{-10}\) or a maximum of 6000 iteration steps is reached.
\subsection{Graph size scaling}
\label{subsec:graph_scaling}
\begin{figure}
    \centering
    \includegraphics[width=0.95\linewidth]{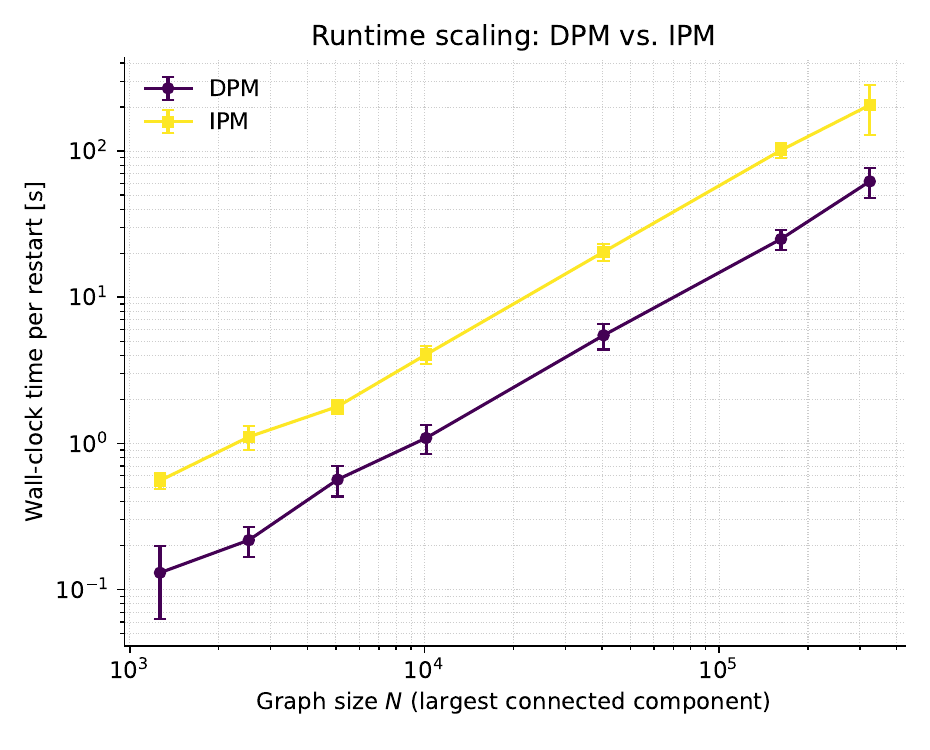}
    \caption{Average measured runtime in seconds and standard deviation of DPM and IPM with the three balancing functions over varying graph sizes. The size is the largest connected component of the graph and the plot is visualized on a log-log scale.}
    \label{fig:runtime_scaling}
\end{figure}

In this experiment we want to analyze the influence of the graph size on the performance of the algorithms.
We generate stochastic block model graphs with two equal communities for different number of nodes \(N\in\N\). The intra-community connection probability between two nodes is \(\frac{8}{N}\) and the inter-community connection probability is \(\frac{1}{N}\). Every edge has a random weight drawn from a uniform distribution between 0 and 1. We run this experiment on the largest connected component of graphs of size \(N\in \{1280, 2560, 5120, 10240, 40960, 163840, 327680\}\).
We generate for every \(N\) the graph once and perform the experiment for \(10\) random initial guesses for every one of the three balancing functions, thus having $30$ runs for every graph size.
The results are displayed in \Cref{tab:graph_scaling_comparison}. The averaged runtime scaling and its standard deviation over the $30$ runs per graph size are displayed in \Cref{fig:runtime_scaling}.
\begin{table}[htbp]
\centering
\footnotesize
\caption{Results of the graph size scaling experiment. The graph size is given in the leftmost column, and underneath in brackets we report the size of the largest connected component.}
\label{tab:graph_scaling_comparison}
\resizebox{\textwidth}{!}{%
\begin{tabular}{r|l|ccc|ccc}
\toprule
 & & \multicolumn{3}{c|}{\textbf{DPM}} & \multicolumn{3}{c}{\textbf{IPM}} \\
\cmidrule(lr){3-8}
 \textbf{\(N\)} & & Outer iter. & Time [s] & RQ-value & Outer iter. & Time [s] & RQ-value \\
\midrule
1280 & \textbf{CC} & \(2 - 4\) & \(0.174\pm0.054\) & \(0.0742 - (10)\) & \(4 - 7\) & \(0.539\pm0.076\) & \(0.0742 - (10)\) \\
(1265) & \textbf{RC} & \(2 - 3\) & \(0.076\pm0.014\) & \(2.77 \times 10^{-6} - (10)\) & \(7 - 7\) & \(0.519\pm0.016\) & \(2.77 \times 10^{-6} - (10)\) \\
 & \textbf{NC} & \(2 - 4\) & \(0.141\pm0.075\) & \(2.72 \times 10^{-5} - (6)\) & \(4 - 7\) & \(0.611\pm0.057\) & \(2.72 \times 10^{-5} - (10)\) \\
\midrule
2560 & \textbf{CC} & \(2 - 3\) & \(0.263\pm0.062\) & \(0.0841 - (10)\) & \(6 - 9\) & \(0.992\pm0.145\) & \(0.0841 - (10)\) \\
(2532) & \textbf{RC} & \(2 - 3\) & \(0.183\pm0.024\) & \(4.84 \times 10^{-6} - (3)\) & \(7 - 8\) & \(1.052\pm0.069\) & \(4.84 \times 10^{-6} - (10)\) \\
 & \textbf{NC} & \(2 - 2\) & \(0.208\pm0.012\) & \(1.47 \times 10^{-5} - (4)\) & \(5 - 11\) & \(1.281\pm0.249\) & \(1.47 \times 10^{-5} - (10)\) \\
\midrule
5120 & \textbf{CC} & \(2 - 3\) & \(0.644\pm0.097\) & \(0.0318 - (10)\) & \(5 - 7\) & \(1.618\pm0.082\) & \(0.0318 - (10)\) \\
(5066) & \textbf{RC} & \(2 - 3\) & \(0.463\pm0.094\) & \(1.96 \times 10^{-7} - (10)\) & \(7 - 9\) & \(1.776\pm0.111\) & \(1.96 \times 10^{-7} - (10)\) \\
 & \textbf{NC} & \(2 - 3\) & \(0.591\pm0.131\) & \(2.78 \times 10^{-6} - (10)\) & \(7 - 8\) & \(1.968\pm0.155\) & \(2.78 \times 10^{-6} - (10)\) \\
\midrule
10240 & \textbf{CC} & \(2 - 3\) & \(1.351\pm0.229\) & \(0.0284 - (10)\) & \(6 - 11\) & \(4.140\pm0.789\) & \(0.0284 - (5)\) \\
(10116) & \textbf{RC} & \(2 - 3\) & \(0.914\pm0.138\) & \(9.68 \times 10^{-8} - (8)\) & \(8 - 9\) & \(3.640\pm0.161\) & \(9.68 \times 10^{-8} - (10)\) \\
 & \textbf{NC} & \(2 - 2\) & \(1.000\pm0.033\) & \(1.23 \times 10^{-6} - (3)\) & \(9 - 10\) & \(4.386\pm0.300\) & \(1.23 \times 10^{-6} - (10)\) \\
\midrule
40960 & \textbf{CC} & \(2 - 3\) & \(6.270\pm1.329\) & \(0.0174 - (6)\) & \(7 - 11\) & \(21.870\pm2.141\) & \(0.0174 - (1)\) \\
(40487) & \textbf{RC} & \(2 - 2\) & \(4.774\pm0.238\) & \(7.74 \times 10^{-9} - (4)\) & \(9 - 9\) & \(17.068\pm0.092\) & \(7.74 \times 10^{-9} - (10)\) \\
 & \textbf{NC} & \(2 - 3\) & \(5.419\pm0.822\) & \(1.88 \times 10^{-7} - (5)\) & \(10 - 11\) & \(22.327\pm1.016\) & \(1.88 \times 10^{-7} - (10)\) \\
\midrule
163840 & \textbf{CC} & \(2 - 2\) & \(24.103\pm0.713\) & \(6.53 \times 10^{-4} - (4)\) & \(11 - 11\) & \(114.123\pm1.929\) & \(6.53 \times 10^{-4} - (5)\) \\
(161968) & \textbf{RC} & \(2 - 3\) & \(25.578\pm5.462\) & \(2.60 \times 10^{-10} - (10)\) & \(9 - 9\) & \(86.043\pm0.962\) & \(2.60 \times 10^{-10} - (10)\) \\
 & \textbf{NC} & \(2 - 3\) & \(25.380\pm3.673\) & \(1.77 \times 10^{-9} - (10)\) & \(8 - 9\) & \(103.602\pm3.963\) & \(1.77 \times 10^{-9} - (10)\) \\
\midrule
327680 & \textbf{CC} & \(2 - 3\) & \(73.956\pm13.344\) & \(1.11 \times 10^{-4} - (10)\) & \(14 - 14\) & \(314.749\pm0.448\) & \(1.11 \times 10^{-4} - (1)\) \\
(324003) & \textbf{RC} & \(2 - 3\) & \(58.251\pm12.165\) & \(3.26 \times 10^{-10} - (4)\) & \(8 - 8\) & \(146.227\pm0.474\) & \(3.26 \times 10^{-10} - (10)\) \\
 & \textbf{NC} & \(2 - 3\) & \(53.831\pm7.604\) & \(1.51 \times 10^{-10} - (10)\) & \(6 - 6\) & \(158.089\pm0.076\) & \(1.51 \times 10^{-10} - (1)\) \\
\bottomrule
\end{tabular}%
}
\end{table}
\paragraph{Discussion.}
\Cref{fig:runtime_scaling} shows that the measured runtime growth with the graph size is slightly above linear for both methods. A least square fit of a straight line into the log-log plot yields a slope of \(1.12\) for DPM and \(1.09\) for IPM.  DPM is consistently faster than IPM by an average factor of $3.9$.
The number of the outer iterations of DPM is approximately constant and seems to be independent of \(N\).
The results in \Cref{tab:graph_scaling_comparison} show that DPM and IPM reach the same smallest RQ-value, but with different consistencies across multiple runs.
DPM has an edge on the consistency in the Cheeger cut problem and IPM on the ratio cut and normalized cut problem.
Overall DPM reaches 157 out of 210 times the smallest RQ-value while IPM reaches it 173 out of 210 times.
\paragraph{Implementation details.}
We use the same implementation of the IPM as in \Cref{subsec:graph_scaling}. The LP in DPM gets solved with the flow-based solver in \eqref{eq:LP_dual_norm_tv_flow}. We use the same number of $60$ outer iteration for DPM and the same stopping criterion as in \Cref{subsec:graph_scaling}.
We work on the largest connected component of the graph to ensure that the graphs are connected.
\subsection{Unweighted graphs}
\label{subsec:unweighted_graph}
We repeat the experiments from \Cref{subsec:graph_scaling} with unweighted SBM graphs, where all edge weights are set to one.
The results can be found in \Cref{tab:unweighted_scaling_comparison}.
\begin{table}[htbp]
\centering
\footnotesize
\caption{Results of the graph size scaling experiment with unweighted edges. The actual size is given in the leftmost column, and in brackets we report the size of the largest connected component.}
\label{tab:unweighted_scaling_comparison}
\resizebox{\textwidth}{!}{%
\begin{tabular}{r|l|ccc|ccc}
\toprule
 & & \multicolumn{3}{c|}{\textbf{DPM}} & \multicolumn{3}{c}{\textbf{IPM}} \\
\cmidrule(lr){3-8}
 \textbf{\(N\)} & & Outer iter. & Time [s] & RQ-value & Outer iter. & Time [s] & RQ-value \\
\midrule
1280 & \textbf{CC} & \(3 - 3\) & \(0.137\pm0.003\) & \(0.0923 - (5)\) & \(7 - 12\) & \(0.824\pm0.140\) & \(0.0954 - (1)\) \\
(1265) & \textbf{RC} & \(2 - 3\) & \(0.074\pm0.012\) & \(3.96 \times 10^{-4} - (10)\) & \(5 - 7\) & \(0.473\pm0.090\) & \(3.96 \times 10^{-4} - (10)\) \\
 & \textbf{NC} & \(3 - 5\) & \(0.189\pm0.020\) & \(3.29 \times 10^{-5} - (1)\) & \(5 - 12\) & \(0.834\pm0.124\) & \(3.29 \times 10^{-5} - (1)\) \\
\midrule
2560 & \textbf{CC} & \(3 - 3\) & \(0.327\pm0.010\) & \(0.0992 - (9)\) & \(6 - 16\) & \(1.453\pm0.312\) & \(0.1839 - (1)\) \\
(2532) & \textbf{RC} & \(2 - 3\) & \(0.158\pm0.027\) & \(1.98 \times 10^{-4} - (10)\) & \(4 - 8\) & \(0.803\pm0.254\) & \(1.98 \times 10^{-4} - (10)\) \\
 & \textbf{NC} & \(4 - 4\) & \(0.433\pm0.008\) & \(1.74 \times 10^{-5} - (1)\) & \(5 - 13\) & \(1.410\pm0.276\) & \(1.72 \times 10^{-5} - (1)\) \\
\midrule
5120 & \textbf{CC} & \(3 - 3\) & \(0.758\pm0.025\) & \(0.1031 - (1)\) & \(6 - 6\) & \(1.673\pm0.084\) & \(0.2000 - (10)\) \\
(5066) & \textbf{RC} & \(3 - 3\) & \(0.500\pm0.006\) & \(6.58 \times 10^{-5} - (10)\) & \(6 - 7\) & \(1.094\pm0.183\) & \(6.58 \times 10^{-5} - (10)\) \\
 & \textbf{NC} & \(2 - 4\) & \(0.902\pm0.274\) & \(8.68 \times 10^{-6} - (2)\) & \(6 - 11\) & \(2.405\pm0.301\) & \(8.68 \times 10^{-6} - (10)\) \\
\midrule
10240 & \textbf{CC} & \(3 - 3\) & \(1.649\pm0.076\) & \(0.0993 - (1)\) & \(6 - 20\) & \(5.639\pm2.049\) & \(0.1004 - (1)\) \\
(10116) & \textbf{RC} & \(2 - 2\) & \(0.780\pm0.034\) & \(3.30 \times 10^{-5} - (3)\) & \(6 - 8\) & \(2.767\pm0.498\) & \(3.30 \times 10^{-5} - (10)\) \\
 & \textbf{NC} & \(2 - 4\) & \(1.452\pm0.457\) & \(4.33 \times 10^{-6} - (6)\) & \(7 - 17\) & \(5.521\pm1.164\) & \(4.31 \times 10^{-6} - (1)\) \\
\midrule
40960 & \textbf{CC} & \(3 - 3\) & \(8.527\pm0.239\) & \(0.1014 - (7)\) & \(6 - 12\) & \(21.837\pm5.052\) & \(0.1429 - (10)\) \\
(40487) & \textbf{RC} & \(2 - 3\) & \(5.807\pm1.053\) & \(6.18 \times 10^{-6} - (2)\) & \(6 - 8\) & \(13.644\pm1.565\) & \(6.18 \times 10^{-6} - (10)\) \\
 & \textbf{NC} & \(2 - 4\) & \(6.122\pm2.855\) & \(7.75 \times 10^{-7} - (3)\) & \(11 - 24\) & \(43.788\pm9.364\) & \(7.75 \times 10^{-7} - (10)\) \\
\midrule
163840 & \textbf{CC} & \(5 - 7\) & \(82.568\pm8.296\) & \(0.1016 - (1)\) & \(6 - 8\) & \(92.888\pm8.149\) & \(0.1111 - (10)\) \\
(161968) & \textbf{RC} & \(2 - 3\) & \(22.814\pm3.208\) & \(1.23 \times 10^{-6} - (1)\) & \(6 - 9\) & \(78.807\pm7.208\) & \(1.23 \times 10^{-6} - (9)\) \\
 & \textbf{NC} & \(2 - 2\) & \(23.209\pm1.149\) & \(1.93 \times 10^{-7} - (3)\) & \(6 - 14\) & \(102.989\pm34.743\) & \(1.50 \times 10^{-7} - (10)\) \\
\midrule
327680 & \textbf{CC} & \(3 - 7\) & \(187.783\pm49.423\) & \(0.1011 - (8)\) & \(9 - 80\) & \(951.465\pm500.425\) & \(0.1429 - (10)\) \\
(324003) & \textbf{RC} & \(2 - 2\) & \(48.526\pm1.934\) & \(7.72 \times 10^{-7} - (2)\) & \(8 - 8\) & \(171.350\pm2.905\) & \(7.72 \times 10^{-7} - (10)\) \\
 & \textbf{NC} & \(2 - 5\) & \(62.527\pm30.727\) & \(9.69 \times 10^{-8} - (6)\) & \(5 - 5\) & \(131.547\pm0.102\) & \(1.36 \times 10^{-7} - (3)\) \\
\bottomrule
\end{tabular}%
}
\end{table}
\paragraph{Discussion.}
In \Cref{tab:unweighted_scaling_comparison} we can see that the number of outer iterations of DPM increased compared to the previous unweighted experiment in \Cref{subsec:graph_scaling}. DPM is still faster than IPM, now with an average speed-up of $3.64$, but with higher variance in the speed-up across multiple runs.
Interestingly, in the unweighted setting DPM now outperforms IPM on the RQ-value metric on several occasions: on all CC experiments and one NC, i.e., for \(N=327680\).
On the other hand, IPM has a slight edge on the RQ-value metric in three NC experiments, namely \(N\in\{2560, 10240, 163840\}\). The advantage of IPM is the most pronounced on the latter of these three.
On the CC experiment with a graph of size $N=327680$, the IPM uses up to 80 of the generous 160 outer iterations and recovers in all $10$ experiment runs the same RQ-value.

In the unweighted setting the problem becomes a combinatorial one since for the discrete graph total variation every edge contributes identically per unit of \(|u_i-u_j|\). Nothing distinguishes which edges participate in a near-optimal configuration, only how many. Generic weights break that symmetry and allow continuous solvers to navigate the piecewise linear landscape. Without weight, this landscape might be too flat and thus  the performance of IPM is worse than in the weighted graph setting.  In contrast, DPM uses a discrete and exact solver for the inner problem, which explains why the performance is similar to the weighted graph setting.

\paragraph{Implementation details} We use the same implementation as in \Cref{subsec:graph_scaling}.

\section{Conclusion}
In this work we presented and analyzed the dual-norm power method \eqref{eq:DPM}: a method for the computation of a nonlinear eigenfunction based on an equivalent dual eigenproblem using norm-duality. We showed that it increases the dual Rayleigh quotient monotonically (Lemma~\ref{lem:monotonie_dpm}) and that it converges along a subsequence to a nonlinear eigenfunction whenever the embedding into the underlying norm is compact and the dual space has the Radon--Riesz property (Proposition~\ref{prop:dpm_conv}). These conditions are automatically satisfied in finite dimensions making it usable for any numerical application. We showed that this method is applicable to the continuous total variation eigenproblem.
We validated the method experimentally by numerically computing an eigenfunction of the total variation with homogeneous Neumann and Dirichlet boundary conditions.

We applied the presented approach to the ratio problem of symmetric, positive, normalized, and submodular set functions.
In this special case of submodular set functions, the continuous Lovász extension is given by semi-norms (Proposition \ref{prop:lovasz_porperties}). The dual norm of this norm and its subgradient can be computed by solving a linear program.
Minimizing the ratios of such submodular set functions can be done with the presented dual-norm power method, which involves calculating a subgradient of the Lovàsz extension of the balancing function with a greedy algorithm and solving one linear program every iteration (Corollary \ref{corollary:dpm_for_submodularsetfunctions}).
For balanced graph cut problems \eqref{eq:cheeger}, we showed that the number of constraints of the LP reduces from \(2^N\) to \(N+2|\Ec|\) constraints. Solving this LP can be further sped up on sparse graphs with a min-congestion flow approach.
The dual-norm power method for submodular set functions is essentially hyperparameter free, except the maximum number of outer iterations, and it solves its inner problem exactly.

Numerically, we compared the inverse power method in \cite{Hein_Buehler} with the dual-norm power method on graph cuts with three different balancing functions (Cheeger-, ratio-, and normalized-cut).
We compared these two methods in three different experiments.
The first experiment on the popular two-moons graph and a small SBM graph with known ground truth showed that IPM and DPM yield comparable quality of graph cut values, both often computing the ground-state eigenvector from random initialization, yet DPM proved to be significantly faster.
In the second experiment, we further investigated the speed-up of the DPM compared to the IPM by calculating the mentioned graph cuts for stochastic block model graphs with increasing size.
We observed that DPM is consistently faster than DPM by an average factor of $3.9$ while yielding comparably accurate results.
The last experiment repeated the second one with unweighted graphs. Here, we could leverage the exact discrete inner solver of DPM and outperform IPM on the Cheeger cut problem, while still being faster.

In future work, it would be interesting to see the effectiveness of DPM with non-convex balancing functions as in \cite{Hein_Setzer_2011}. The DPM does not have theoretical guarantees for this scenario, which is also an interesting direction for future research both on the experimental and theoretical side.
We could observe in our conducted experiments that the number of iterations of the DPM did not increase significantly with the size of the graph, i.e., it stayed most of the time almost constant. It would be interesting to investigate if sharper convergence results can be made, or if an explanation for this phenomenon can be found.

\paragraph{Disclosure on AI usage.} Claude code (Sonnet 5) was used to help with the implementation of the numerical experiments on graphs.
Generative AI was not used for the idea behind this work and did not generate the manuscript.
\bibliographystyle{plainurl} 
\bibliography{bibliography.bib}
\end{document}